\documentclass[11 pt]{amsart}
\usepackage{amsmath,amsthm,amsfonts,amssymb,amscd,amsrefs}
\usepackage[top=3cm, bottom=3cm,left=2cm, right=2cm]{geometry}
\allowdisplaybreaks[1]
 \usepackage{enumitem}
\setlist[enumerate]{font=\normalfont}
\usepackage{centernot}
\usepackage[linkcolor=red,citecolor=red,colorlinks=true]{hyperref}
\usepackage[T1]{fontenc}
\usepackage{mathrsfs}
\usepackage{mathtools}
\usepackage{etoolbox}
\usepackage{scalerel,stackengine}
\stackMath
\newcommand\widecheck[1]{%
	\savestack{\tmpbox}{\stretchto{%
			\scaleto{%
				\scalerel*[\widthof{\ensuremath{#1}}]{\kern-.6pt\bigwedge\kern-.6pt}%
				{\rule[-\textheight/2]{1ex}{\textheight}}
			}{\textheight}%
			
		}{0.5ex}}%
	\stackon[1pt]{#1}{\scalebox{-1}{\tmpbox}}%
}
\theoremstyle{definition}
\newtheorem{defn}{Definition}[section]

\newtheorem{eg}[defn]{Example}

\theoremstyle{remark}

\newtheorem{rmk}[defn]{Remark}
\newtheorem{note}[defn]{Note}
\theoremstyle{plain}
\newtheorem{thm}[defn]{Theorem}

\newtheorem{cor}[defn]{Corollary}
\newtheorem{prop}[defn]{Proposition}

\numberwithin{equation}{section}
\makeatletter 

\newcommand{\Rmnum}[1]{\expandafter\@slowromancap\romannumeral #1@}

\makeatother
\makeatletter
\def\imod#1{\allowbreak\mkern10mu({\operator@font mod}\,\,#1)}
\makeatother
\makeatletter 
\patchcmd{\@settitle}{\uppercasenonmath\@title}{}{}{}
\patchcmd{\@setauthors}{\MakeUppercase}{}{}{}
\patchcmd{\section}{\scshape}{}{}{}
\makeatother
\begin{document}
	\title[Strongly  subdifferentiable operators  and  norm attainment]{Differentiability and norm attainment of bounded linear operators between Banach spaces}
	\author{C. R. Jayanarayanan}
    \author{Rishit R Rajpopat}
	\address{Department of Mathematics, Indian Institute of Technology Palakkad, 678557, India}
	\email{crjayan@iitpkd.ac.in}
	\email{rishitraj3@gmail.com, 212214004@smail.iitpkd.ac.in}
	\begin{abstract}
    {In this article, we investigate the differentiability of the operator norm and its relationship with norm attainment in the space of bounded linear operators between Banach spaces. We first prove that if $X$ is a reflexive Banach space with the Kadec-Klee property and $Y$ is a Banach space with the $w^*$-Kadec-Klee property, then the norm of $L(X, Y)$ is strongly subdifferentiable at every compact operator. We also show that if $X$ and $Y$ are Banach spaces with the $w^*$-Kadec-Klee property, then the norm of $X  \hat{\otimes}_{\epsilon} Y$ is strongly subdifferentiable. We further investigate  the norm attainment of operators at which the operator norm is either G\^ateaux differentiable or strongly subdifferentiable at $T$. In particular, we prove that if $X$ and $Y$ are reflexive Banach spaces such that either $X$ or $Y$ has the approximation property, then the G\^ateaux differentiability or the strong subdifferentiability  of the operator norm at $T \in L(X, Y)$ implies that $T$ attains its  norm. Furthermore, if $X$ is a reflexive Banach space and $Y$ is any Banach space such that $K(X, Y)$ is an $M$-ideal in $L(X, Y)$, then the strong subdifferentiability  of the operator norm at $T \in L(X, Y)$ implies that $T$ attains its  norm. If, in addition, $Y$ is reflexive, then the same conclusion holds for  G\^ateaux differentiability of the operator norm.  Finally, we  obtain a class of Banach spaces $X$ and $Y$ for which the set of  operators in $L(X, Y)$ at which the operator norm  is strongly subdifferentiable is dense in $L(X, Y)$.}
	\end{abstract}
	\maketitle
\section{Introduction}
Differentiability properties of the norm play an important role in understanding the geometry of a Banach space. In spaces of bounded linear operators between Banach spaces, studying these properties of the operator norm  provides connections between the geometry of the underlying spaces and the geometric behavior of the operator norm at individual operators. The G\^ateaux and Fr\'echet  differentiability of the operator norm have been extensively studied in the literature (see \cites{WW, GY, H, A}). Strong subdifferentiability  of the norm, introduced in \cite{FP}, is a nonsmooth extension of  Fr\'echet differentiability of the norm. In this article, we investigate the strong subdifferentiability of the operator norm and norm attainment of operators at which the norm is strongly subdifferentiable or G\^ateaux differentiable.


  In this article, we consider Banach spaces over the field $\mathbb{R}$. For a Banach space $X$; let $B_X$ and $S_X$ denote the closed unit ball and  the unit sphere of $X$ respectively. We consider every Banach space $X$, under the canonical embedding, as a subspace of $X^{**}$. For Banach spaces $X$ and $Y$, let ${L}(X, Y)$ denote the space of all bounded linear operators from $X$ to $Y$, ${K}(X, Y)$ denote the space of all compact operators from $X$ to $Y$, and $B(X\times Y)$ denote the bounded bilinear forms from $X\times Y$ to $\mathbb{R}$. When $X=Y$, we denote $L(X, Y)$ by $L(X)$ and $K(X, Y)$ by $K(X)$. For $T\in L(X, Y)$, let $M_T$ denote the set of all unit vectors in $X$ at which $T$ attains its norm, that is, $M_T=\{x\in S_X: \|Tx\|=\|T\|\}$. An operator $T \in L(X, Y)$ is said to be norm-attaining if $M_T \neq \emptyset$. The essential norm $\|T\|_e$ of a bounded operator $T\in {L}(X, Y)$ is the distance from $T$ to $K(X, Y)$, that is, $\|T\|_e = d(T, {K}(X, Y))$.

We say  that the norm of a Banach space $X$ is G\^ateaux differentiable at a vector $x \in X$ if  
$
\lim _{t \rightarrow 0} \frac{\|x+t y\|-\|x\|}{t} 
$
exists for every $y \in X$. The norm of $X$ is said to be  Fr\'echet differentiable at   $x\in X$ if this limit is uniform for every $y \in B_X$. The norm of $X$ is called Fr\'echet (resp. G\^ateaux) differentiable if it is Fr\'echet (resp. G\^ateaux) differentiable at every point of $X \backslash\{0\}$.  A vector $x \in S_X$ is said to be a smooth point of $B_X$ if there exists a unique $x^* \in S_{X^*}$ such that $x^*(x)=\|x\|$. It is well known that the norm of $X$ is G\^ateaux differentiable at $x\in S_X$ if and only if $x$ is a smooth point of $X$. The following extension of Fr\'echet differentiability was introduced in \cite{FP}.

\begin{defn}[\cite{FP}]
 The norm of a Banach space $X$ is said to be  strongly subdifferentiable  at $x\in X$ if the one sided limit, $\lim_{t\to 0^+}\frac{\|x+ty\|-\|x\|}{t}$ exists uniformly for $y\in B_X$. We say that the norm of $X$ is strongly subdifferentiable if it is strongly subdifferentiable at every point of $S_X$.
\end{defn}
It is well known that the norm of every finite dimensional Banach space is strongly subdifferentiable.  Moreover, the norm  of a Banach space $X$ is Fr\'echet differentiable at $x \in X$ if and only if it is both G\^ateaux differentiable and strongly subdifferentiable at $x$ (see \cite{FP}).


In \cite{CPW}, Contreras et al. characterized strong subdifferentiability in $C^*$-algebras. For a Hilbert space $H$,  it follows  from \cite{CPW}*{Theorem 1} that the norm of $L(H)$ is strongly subdifferentiable at all compact operators. Furthermore, for $1<p, q<\infty$, it follows from \cite{SS}*{Theorem 3.1} that the norm of $L(\ell_p, \ell_q)$ is strongly subdifferentiable at all compact operators.  In general, the norm of $L(X, Y)$ need not be strongly subdifferentiable at all compact operators. For instance, the norm of $\ell_1 = L(c_0, \mathbb{R})$ is strongly subdifferentiable only at those sequences that have finitely many nonzero terms (see \cite{FP}). Hence, it is natural to look for some conditions on the Banach spaces $X$ and $Y$ such that the norm of $L(X, Y)$ is strongly subdifferentiable at all compact operators. In Section \ref{ssdlo}, we identify a class of Banach spaces $X$ and $Y$ such that the norm of $L(X, Y)$ is strongly subdifferentiable at all compact operators. We begin by recalling various Kadec-Klee properties from \cite{P}.

A Banach space $X$ has the Kadec property if the weak and norm topologies coincide on $S_X$. It  has the $w^*$-Kadec property if the weak$^*$ and norm topologies coincide on $S_{X^*}$. The space  $X$ has the Kadec-Klee property if every weak convergent sequence in $S_X$ is also norm convergent. Analogously, we say $X$ has the $w^*$-Kadec-Klee property if every weak$^*$ convergent sequence in $S_{X^*}$ is also norm convergent. It follows from \cite{P}*{Theorem 4} that a Banach space $X$ has the $w^*$-Kadec property if and only if it has the $w^*$-Kadec-Klee property.

In Section \ref{ssdlo}, we prove that if $X$ is a reflexive Banach space with the Kadec-Klee property and $Y$ is a Banach space with the $w^*$-Kadec-Klee property, then we show that the norm of $L(X, Y)$ is strongly subdifferentiable at all compact operators, and hence the norm of the injective tensor product of $X^*$ and $Y$ is strongly subdifferentiable. Moreover, if $X$ and $Y$ are Banach spaces with the $w^*$-Kadec-Klee property, then norm of the injective tensor product of $X$ and $Y$ is strongly subdifferentiable. We also show that if $X$ and $Y$ are reflexive Banach spaces such that $X$ and $Y^*$ have the Kadec-Klee property, and $K(X, Y)$ is an $M$-ideal in $L(X, Y)$, then the norm of $L(X, Y)$ is strongly subdifferentiable at every operator $T$ satisfying $\|T\|_e < 1$. 
 Recall that a closed subspace $J$ of a Banach space $X$ is said to be an $M$-ideal in $X$ if there exists a projection $P \in L(X^*)$ such that the range  of $P$ is $J^{\perp}$ (the annihilator of $J$ in $X^*$) and $\|x^*\|=\|Px^*\|+\|x^*-Px^*\|$ for every $x^* \in X^*$. 
 For $1\leq p<\infty$, a Banach space $X$ is said to be an $M_p$-space if $K(X\oplus_pX)$ is an M-ideal in $L(X\oplus_pX)$, where the norm on the direct sum $X\oplus_pX$ is defined as $\|(x_1, x_2)\|=(\|x_1\|^p+\|x_2\|^p)^{\frac{1}{p}}$ for every $x_1, x_2 \in X$ (see \cite{HWW} for more details).   

In Section~\ref{ssdna}, we discuss  the problem of norm attainment of operators between Banach spaces. Although bounded operators need not attain their norm, compact operators defined on reflexive Banach spaces always attain their norm. 
In \cite{H}, it is shown that an operator $T\in L(X,Y)$ attains its norm whenever the operator norm is   Fr\'echet differentiable at $T$. We know that  the  operator norm of $L(X,Y)$ is  Fr\'echet differentiable at $T$ if and only if it is both G\^ateaux differentiable and strongly subdifferentiable at $T$. In Section~\ref{ssdna},  we investigate conditions under which  G\^ateaux differentiability or strong subdifferentiability of the operator norm at $T$ ensures the norm attainment of $T$. For infinite dimensional separable Banach spaces $X$ and $Y$  belonging to the classes $(M_p)$ and $(M_q)$, respectively, for some $1<p, q<\infty$, it is shown in \cite{WW} that if the operator norm is  G\^ateaux differentiable at $T\in S_{L(X, Y)}$, then $\|T\|_e<1$ and $T$ attains its norm. By Theorem~1 of  \cite{GY}, the same conclusion holds when $X=\ell_p$ for $1<p<\infty$ and $Y$ is any Banach space such that $K(\ell_p, Y)$ is an M-ideal in $L(\ell_p, Y)$.
However, G\^ateaux differentiability alone does not, in general, ensure norm attainment, as shown in Example~\ref{gdnaeg}. In Section~\ref{ssdna}, we show that if $X$ and $Y$ are reflexive Banach spaces such that $K(X, Y)$ is an $M$-ideal in $L(X, Y)$, then every operator at which the norm of $L(X, Y)$ is G\^ateaux differentiable attains its norm. Moreover, we also prove that if $X$ and $Y$ are reflexive Banach spaces such that either $X$ or $Y$ has the approximation property (see \cite{R} for definition), then every operator at which the norm of $L(X, Y)$ is G\^ateaux differentiable attains its norm. Furthermore, we provide classes of Banach spaces $X$ and $Y$ for which the notions of G\^ateaux differentiability and  Fr\'echet differentiability coincide in $L(X, Y)$. 


Since strong subdifferentiability is the non-smooth generalization of Fr\'echet differentiability, we also investigate whether an operator at which the operator norm is strongly subdifferentiable necessarily attains its norm. In \cite{GI}, Godefroy and Indumathi  proved that if the norm of $X^*$ is strongly subdifferentiable at $f\in X^*$, then $f$ attains its norm.
 In \cite{SS}, it is  proved that if the norm of $L(H)$ or $L(\ell_p, \ell_q)$ is strongly subdifferentiable at $T$, then $T$ attains its norm. However, strong subdifferentiability alone does not, in general, ensure norm attainment, as shown in Example~\ref{ssdnaeg}. In Section \ref{ssdna}, we show that if $X$ is a reflexive Banach space and $Y$ is any Banach space such that $K(X, Y)$ is an $M$-ideal in $L(X, Y)$, then every operator at which the norm of $L(X, Y)$ is strongly subdifferentiable attains its norm. Moreover, we also prove that if $X$ and $Y$ are reflexive Banach spaces such that $X$ or $Y$ has the approximation property, then every operator at which the norm of $L(X, Y)$ is strongly subdifferentiable attains its norm.

A classical result by Mazur states that if $X$ is a separable Banach space, then the norm of $X$ is G\^ateaux differentiable on a dense subset of $X$ (see \cite{RH}). Moreover, it follows from \cite{FP}*{Theorem 5.1} that if the norm of $X$ is strongly subdifferentiable, then the norm of $X$ is Fr\'echet differentiable on a dense $G_{\delta}$ subset of $X$. A  characterization was provided in \cite{CPW} for the norm of a $C^*$-algebra to be strongly subdifferentiable at a dense subset. As a corollary, we get that if $H$ is a Hilbert space, then the set of all points at which the norm of $L(H)$ is strongly subdifferentiable is dense in $L(H)$. A similar result on density was proved in \cite{SS} for the space $L(\ell_p, \ell_q)$ $(1<p, q<\infty)$. In Section \ref{ssdden}, we investigate the problem of the density of operators at which the operator norm is  strongly subdifferentiable.  We prove that under suitable conditions on the codomain $Y$, the norm of $L(X, Y)$ is strongly subdifferentiable at every  absolutely strongly exposing operator (see Definition~\ref{ase}). As a consequence, we obtain density results for operators at which the operator norm is strongly subdifferentiable.

\section{Strong subdifferentiability in the space of bounded linear operators}
\label{ssdlo}
In this section, we identify  conditions on the Banach spaces $X$ and $Y$ that ensure strong subdifferentiability of the norm of  $L(X, Y)$ at certain  classes of operators. Since $L(X, Y^*)$ is linearly isometric to $B(X \times Y)$ (see \cite{R}), we first study the strong subdifferentiability of the norm of $B(X\times Y)$.
Towards this, we now introduce a property of bounded bilinear forms and show that, under suitable assumptions on the underlying Banach spaces, this property implies strong subdifferentiability of the norm at the bilinear form. 

We write $x_{\alpha} \xrightarrow{w}x$ when  the net $(x_{\alpha})$ converges weakly to $x$ in $X$ and $x^*_{\alpha} \xrightarrow{w^*}x^*$ when the  net $(x^*_{\alpha})$ converges to $x^*$ in the weak$^*$ topology of $X^*$.

\begin{defn}\label{defnp3}
    Let $X$ and $Y$ be Banach spaces, and let $B \in S_{B(X^* \times Y^*)}$. We say that $B$ has the weak$^*$-maximizing property if the following holds:   for any net $((x^*_{\alpha}, y^*_{\alpha}))$ in $ S_{X^*} \times S_{Y^*}$ with 
    $B(x^*_{\alpha}, y^*_{\alpha}) \to 1$,  whenever a subnet $((x^*_{\alpha_{\beta}}, y^*_{\alpha_{\beta}}))$ satisfies  $x^*_{\alpha_{\beta}} \xrightarrow{w^*}x^*$ and $y^*_{\alpha_{\beta}} \xrightarrow{w^*}y^*$ for some $x^* \in B_{X^*}$ and $y^* \in B_{Y^*}$, we have $B(x^*_{\alpha_{\beta}}, y^*_{\alpha_{\beta}}) \to B(x^*, y^*)$.
\end{defn}
We now prove that, under suitable conditions on $X$ and $Y$, the norm of $B(X^*\times Y^*)$ is strongly subdifferentiable at every bilinear form with the weak$^*$-maximizing property.
\begin{prop}\label{ssdp3}
   Let $X$ and $Y$ be Banach spaces with the $w^*$-Kadec-Klee property.  If $B \in S_{B(X^*\times Y^*)}$ has the weak$^*$-maximizing property, then the norm of $B(X^* \times Y^*)$ is strongly subdifferentiable at $B$. 
\end{prop}
\begin{proof}
 We first show that $B$ attains its norm.  Let $(x^*_n, y^*_n) \in S_{X^*} \times S_{Y^*}$ be such that $B(x^*_n, y^*_n) \to 1$. Since $B_{X^*}$ and  $B_{Y^*}$ are weak$^*$ compact, we have that $B_{X^*}\times B_{Y^*}$ is compact in the product topology. Hence there exists a subnet $((x^*_{\alpha}, y^*_{\alpha}))$ of $((x^*_n, y^*_n))$ such that $(x^*_{\alpha}, y^*_{\alpha}) \to (x_0^*, y_0^*)$ in the product topology  for some $(x_0^*, y_0^*) \in B_{X^*}\times B_{Y^*} $. Thus, $x^*_{\alpha} \xrightarrow{w^*}x_0^*$ and $y^*_{\alpha} \xrightarrow{w^*}y_0^*$. Since $B$ satisfies the weak$^*$-maximizing property, we have $B(x^*_{\alpha}, y^*_{\alpha}) \to B(x_0^*, y_0^*)$. Hence, $B(x_0^*, y_0^*) = 1$ and $\|x_0^*\| =\|y_0^*\|=1$. Therefore, $B$ attains its norm.

 We next show that $B$ satisfies the sufficient condition in \cite{SS}*{Lemma 2.5}. Assume that the condition is not satisfied. Then there exists $\varepsilon >0$ such that for every $\alpha \in [1, \infty)$, there exists $(x^*_{\alpha}, y^*_{\alpha}) \in S_{X^*} \times S_{Y^*}$ such that $B(x^*_{\alpha}, y^*_{\alpha}) > 1-\frac{1}{\alpha}$ and $\max \{\|x_0^* -x^*_{\alpha}\|, \|y_0^* -y^*_{\alpha} \| \} \geq \varepsilon$ for every $(x_0^*, y_0^*) \in S_{X^*} \times S_{Y^*}$ satisfying $B(x_0^*, y_0^*)=1$. Now take $[1, \infty)$ as the directed set with the usual order and $((x_{\alpha}^*, y^*_{\alpha}))_{\alpha \in [1, \infty)}$ be the corresponding net in $S_{X^*} \times S_{Y^*}$. Let $\eta >0$ be given. Then there exists $\alpha_0 \in [1, \infty)$ such that $\frac{1}{\alpha_0} < \eta$. Now for each $\alpha \geq \alpha_0$, we have $|B(x^*_{\alpha}, y^*_{\alpha})-1 | \leq \frac{1}{\alpha} \leq \frac{1}{\alpha_0}<\eta$.
   Thus, $B(x^*_{\alpha}, y^*_{\alpha}) \to 1$. Since $B_{X^*}$ and  $B_{Y^*}$  are weak$^*$  compact, by a similar argument given in the previous paragraph, we can find a subnet $((x^*_{\alpha_{\beta}}, y^*_{\alpha_{\beta}}))$ of $((x^*_{\alpha}, y^*_{\alpha}))$ such that $x^*_{\alpha_{\beta}} \xrightarrow{w^*}x^*$ and $y^*_{\alpha_{\beta}} \xrightarrow{w^*} y^*$ for some $x^* \in B_{X^*}$ and $y^* \in B_{Y^*}$. Since $B$ satisfies the weak$^*$-maximizing property, we have $B(x^*_{\alpha_{\beta}}, y^*_{\alpha_{\beta}}) \to B(x^*, y^*)$. Hence, $B(x^*, y^*)=1$ and $\|x^*\|=\|y^*\|=1$. By \cite{P}*{Theorem 4}, it follows that $X$ and $Y$ have the $w^*$-Kadec property if and only if they have the $w^*$-Kadec-Klee property. Thus, we have $x^*_{\alpha_{\beta}} \to x^*$ and $y^*_{\alpha_{\beta}} \to y^*$, which is a contradiction. 
\end{proof}

Our next result establishes  the strongly subdifferentiability of the norm of $L(X^*, Y)$  at all operators in the space $K_{w^*}(X^*, Y)$ of all weak$^*$-weak continuous compact operators.  Recall from \cite{R} that the map  $G : B(X\times Y) \to L(X, Y^*)$ given by $G(B)=L_B$ is an onto linear isometry, where $L_B : X \to Y^*$ is defined as $L_B(x)(y)=B(x, y)$. We denote the injective tensor product of Banach spaces $X$ and $Y$ by $X  \hat{\otimes}_{\epsilon} Y$.
\begin{prop}\label{ssdcmt3}
    Let $X$ and $Y$ be Banach spaces with the $w^*$-Kadec-Klee property. Then the following hold:
    \begin{enumerate}[label=(\alph*)]
    \item \label{wcomp} The norm of $L(X^*, Y)$ is 
    strongly subdifferentiable at all compact operators that are weak$^*$-weak continuous.
    \item \label{tensor}The norm of $X  \hat{\otimes}_{\epsilon} Y$ is strongly subdifferentiable.
    \end{enumerate}

\end{prop}
\begin{proof}
    Let $K \in S_{L(X^*, Y)}$ be a compact operator that is weak$^*$-weak continuous. Since $L(X^*, Y)$ canonically embeds isometrically into $L(X^*, Y^{**})$, there exists a bounded bilinear form $B \in B(X^* \times Y^*)$ such that $L_B=K$. We  now show that $B$ has the weak$^*$-maximizing property. Let  $((x^*_{\alpha}, y^*_{\alpha}))$ be a net in $ S_{X^*} \times S_{Y^*}$  such that
   $ B(x^*_{\alpha}, y^*_{\alpha}) \to 1$. Let $((x^*_{\alpha_{\beta}}, y^*_{\alpha_{\beta}}))$ be a subnet satisfying $x^*_{\alpha_{\beta}} \xrightarrow{w^*}x^*_0$ and $y^*_{\alpha_{\beta}} \xrightarrow{w^*}y^*_0$, where $x_0^* \in B_{X^*}$ and $y^*_0 \in B_{Y^*}$. Since $K$ is weak$^*$-weak continuous, $K(x^*_{\alpha_{\beta}}) \xrightarrow{w} K(x^*_0)$. 
   Now it follows from the compactness of $K$ that $K (x^*_{\alpha_{\beta}})\to K(x^*_0)$.
    Since $K(x^*_{\alpha_{\beta}})$  and $K(x^*_0)$  are elements of $Y$ and $y^*_{\alpha_{\beta}} \xrightarrow{w^*} y^*_0$,
   we have $K(x^*_{\alpha_{\beta}})(y^*_{\alpha_{\beta}})=y^*_{\alpha_{\beta}}(K(x^*_{\alpha_{\beta}})) \to y^*_0(K(x^*_0))=K(x^*_0)(y^*_0)$, that is, $B(x^*_{\alpha_{\beta}}, y^*_{\alpha_{\beta}}) \to B(x^*_0, y^*_0)$. Hence, by Proposition \ref{ssdp3}, the norm of $B(X ^*\times Y^*)$ is strongly subdifferentiable at $B$. Since $B(X^* \times Y^*)$ is isometric to $L(X^*,Y^{**})$, the norm of $L(X^*, Y^{**})$ is strongly subdifferentiable at $K$. Now, as $L(X^*, Y)$ embeds isometrically into $L(X^*, Y^{**})$, it follows that the norm of $L(X^*, Y)$ is strongly subdifferentiable at $K$.

 \ref{tensor}.  By \cite{RS}, we have that $X \hat{\otimes}_{\epsilon} Y \subset K_{w^*}(X^*, Y)$. Hence, \ref{tensor} follows from \ref{wcomp}.
\end{proof}
\begin{rmk}\label{ssdrmk}

 Let $X$ be a Banach space.  If $K(X)$ is an $M$-ideal in $L(X)$, then by \cite{HWW}*{Chapter \Rmnum{6}, Proposition 4.15 and Theorem 4.17}, it follows that $X$ has the $w^*$-Kedec-Klee property. It is easy to see that  $X$ has the $w^*$-Kadec-Klee property, if $X^*$ has the locally uniformly rotund (LUR) property.
\end{rmk}

As a consequence of Proposition \ref{ssdcmt3}, we show that, under suitable assumptions on $X$ and $Y$, the norm of $L(X, Y)$ is strongly subdifferentiable at all compact operators.

\begin{prop}\label{ssdcmt2}Let $X$ be a reflexive Banach space with the Kadec-Klee property and $Y$ be a Banach space with the $w^*$-Kadec-Klee property. Then the following hold:
\begin{enumerate}[label=(\alph*)]
   \item \label{ssd}The norm of $L(X , Y)$ is strongly subdifferentiable at all compact operators.
    \item \label{Gat-Fre}The norm of $L(X, Y)$ is G\^ateaux differentiable at a compact operator $T$ if and only if it is Fr\'echet differentiable at $T$.
    \item\label{tensorssd} The norm of $X^* \hat{\otimes}_{\epsilon} Y$ is strongly subdifferentiable.
\end{enumerate}
     
\end{prop}
\begin{proof}
   \ref{ssd}.  By \cite{P}*{Theorem 4}, it follows that $Y$ has the $w^*$-Kadec property if and only if it has the $w^*$-Kadec-Klee property. Since $X$ is reflexive, it follows from \cite{P}*{Theorem 4} that $X$ has the Kadec property if and only if it has the Kadec-Klee property. Now, by \cite{RS}, we have $K(X, Y) \cong K_{w^*}(X^{**}, Y)$ and hence the result follows from Proposition \ref{ssdcmt3}.
   
\ref{Gat-Fre}. Follows immediately from \ref{ssd} .

\ref{tensorssd}. By \cite{R}, we have that $X^* \hat{\otimes}_{\epsilon} Y \subseteq K(X, Y)$. Now the result follows from \ref{ssd}.
\end{proof}

\begin{rmk}
    Let $(\Omega_1, \mu, \Sigma_1)$ and $(\Omega_2, \nu, \Sigma_2)$ be measure spaces where $\mu$ and $\nu$ are positive measures. For $1<p, q<\infty$, by Proposition \ref{ssdcmt2} we have that the norms of $L(L_p(\mu), L_q(\nu))$ and $L(L_p(\mu), c_0)$ is strongly subdifferentiable at all compact operators respectively. 
\end{rmk}
\begin{note}\label{note}
For the next result, we need to consider a sequential version of the weak$^*$-maximizing property. This motivates the following definition, which is obtained by replacing nets with sequences in the definition of the weak$^*$-maximizing property. Let $X$ and $Y$ be Banach spaces. We say that $B \in S_{B(X^*\times Y^*)}$ has the weak$^*$-sequential-maximizing property if the following holds: for any sequence $((x^*_n, y^*_n))$ in $ S_{X^*} \times S_{Y^*}$ with $B(x^*_n, y^*_n) \to 1$,  whenever a subsequence $((x^*_{n_{k}}, y^*_{n_{k}}))$ satisfies  $x^*_{n_{k}} \xrightarrow{w^*}x^*$ and $y^*_{n_{k}} \xrightarrow{w^*}y^*$ for some $x^* \in B_{X^*}$ and $y^* \in B_{Y^*}$, we have $B(x^*_{n_{k}}, y^*_{n_{k}}) \to B(x^*, y^*)$. Observe that, under the additional assumption that $B_{X^*}$ and $B_{Y^*}$ are weak$^*$-sequentially compact,  one can obtain results similar to Proposition \ref{ssdp3} and Proposition \ref{ssdcmt3} using the weak$^*$-sequential-maximizing property of bilinear forms.
\end{note}
For $1<p, q< \infty$ and $T \in L(\ell_p, \ell_q)$, it is shown in \cite{SS}*{Theorem 3.1} that if  $\|T\|_e<\|T\|$, then the norm of $L(\ell_p, \ell_q)$ is strongly subdifferentiable at $T$. We extend this result to a broader class  of Banach spaces  $X$ and $Y$.

\begin{prop}\label{ssdess}
 Let $X$ and $Y$ be reflexive Banach spaces such that $X$ and $Y^*$ have the Kadec-Klee property and $K(X, Y)$ is an $M$-ideal in $L(X, Y)$. If $T \in S_{L(X, Y)}$ satisfies  $\|T\|_e < 1$, then the norm of $L(X, Y)$ is strongly subdifferentiable at $T$.  
\end{prop}
 \begin{proof}
   Since $Y$ is reflexive, the map $G : B(X\times Y^*) \to L(X, Y)$ given by $G(B)=L_B$ is an onto linear isometry, where $L_B : X \to Y$ is defined as $L_B(x)(y^*)=B(x, y^*)$. Let $T\in L(X, Y)$ be such that $\|T\|_e<1$. Then there exits $B \in B(X \times Y^*)$ such that $L_B=T$. We show that $B$ has the weak$^*$-sequential-maximizing property. Let $((x_n, y_n^*))$  be a sequence in $ S_X \times S_{Y^*}$
 such that $B(x_n, y_n^*) \to 1$. Let $((x_{n_k}, y^*_{n_k}))$ be a subsequence of $((x_n, y^*_n))$ such that  $ x_{n_k} \xrightarrow{w} x_0$ and $y^*_{n_k} \xrightarrow{w} y^*_0$, where $x_0 \in B_X$ and $y^*_0 \in B_{Y^*}$. Observe that $|B(x_{n_k}, y^*_{n_k})| = |Tx_{n_k}(y^*_{n_k})| \leq \|Tx_{n_k}\| \|y^*_{n_k}\| \leq \|Tx_{n_k}\| \leq 1$. Thus $\|Tx_{n_k} \| \to 1$. Since $\|T \| _e <1$, from the proof of \cite{JR}*{Proposition 2.7},
    we have that $x_{n_k} \to x_0$. Therefore, $Tx_{n_k} \to Tx_0$. We now have $B(x_{n_k}, y^*_{n_k}) = Tx_{n_k}(y^*_{n_k}) \to Tx_0(y^*_0)=B(x_0, y^*_0)$. Hence, $B$ has the weak$^*$-sequential-maximizing property. Therefore, by Note \ref{note}, the norm of $B(X\times Y^*)$ is strongly subdifferentiable at $B$. Hence, the norm of $L(X, Y)$ is strongly subdifferentiable at $T$.
 \end{proof}

\begin{rmk}
    Observe that if $X$ is a reflexive Banach space such that $K(X)$ is an $M$-ideal in $L(X)$, then it follows from \cite{HWW}*{Chapter \Rmnum{6}, Proposition 4.15 and Theorem 4.17} that $X$ and $X^*$ have the Kadec-Klee property. Hence the conclusion of Proposition \ref{ssdess} holds for $T \in L(X)$ under the sole assumption that $X$ is reflexive and $K(X)$ is an $M$-ideal in $L(X)$.
\end{rmk}

\section{Differentiability and norm attainment}
\label{ssdna}
 In this section,  we investigate conditions under which  G\^ateaux differentiability or strong subdifferentiability of the operator norm at an operator $T$ implies that $T$ attains its norm. The following example shows that the G\^ateaux differentiability  of the operator norm at $T$ need not ensure the norm attainment of $T$.
 

\begin{eg}
\label{gdnaeg}
    Consider $f : c_0 \to \mathbb{R} $ defined as $f(x)=\sum_{n=1}^{\infty} \frac{x_n}{2^n}$. Then  $f \in S_{\ell_1}$ and the norm of $\ell_1$ is G\^ateaux differentiable at $f$ (see \cite{DGZ}), but $f$ does not attain its norm. 
\end{eg}

We now provide a general class of  Banach spaces $X$ and $Y$  for which an operator $T\in L(X, Y)$  attains its norm whenever the operator norm is G\^ateaux differentiable  at $T$.

For a nonzero $x\in X$,  we denote by $J(x)$ the set of all supporting functionals of $B_X$ at $x$, that is, $ J(x) = \{x^* \in S_{X^*} : x^*(x)=\|x\| \}$. For a convex subset $C$ of a Banach space $X$, we denote the set of all extreme points of $C$ by $\text{ext}(C)$. For  $x \in X$ and $y^* \in Y^*$, define $\phi_{x,y^*} : L(X, Y) \to \mathbb{R}$ by $\phi_{x,y^*}(A) = y^*(Ax)$, for $A\in L(X, Y)$. Then $\phi_{x, y^*} \in L(X, Y)^*$ and $\| \phi_{x,y^*}\| =\|x \| \|y^*\|$.

\begin{thm}\label{gdna}
Let $X$ and $Y$ be reflexive Banach spaces such that $K(X, Y)$ is an M-ideal in $L(X, Y)$. If $T$ is a smooth point of the closed unit ball of $L(X, Y)$, then $T$ attains its norm. 
\end{thm}
\begin{proof}

 Let $T$ be a smooth point of the closed unit ball of $L(X, Y)$. Then $J(T)=\{\psi\}$, where $\psi \in \text{ext}\left(B_{L(X, Y)^*}\right)$. Let $(x_n)$ be a sequence in $S_X$ such that $\|Tx_n\| \to 1$. Choose $y^*_n \in S_{Y^*}$ such that $y^*_n(Tx_n)=\|Tx_n\|$. Let $\phi_n=\phi_{x_n, y^*_n}$. Since $\|\phi_n\|=\|\phi_n|_{K(X, Y)}\|=1$ and $K(X, Y)$ is an $M$-ideal in $L(X, Y)$, by \cite{HWW}*{Chapter \Rmnum{1}, Proposition 1.12 and Remark~1.13}, we get that $\phi_n$ belongs to the isometric copy of $K(X, Y)^*$ in $L(X, Y)^*$, which we continue to denote by $K(X, Y)^*$. Therefore,  $\phi_n \in K(X, Y)^*$ and $\phi_n(T) \to 1$.
Moreover, by \cite{M}*{Chapter 5, Theorem 5.4.19}, we have $\phi_n \xrightarrow{w^*}\psi$. 
We now show that $(\phi_n)$ is weakly convergent in $K(X, Y)^*$. 
Using the identification in \cite{C}*{Theorem 3.3} and \cite{HWW}*{Chapter \Rmnum{6}, Proposition 4.11}, we have that $L(X, Y)$ is canonically linearly isometric to $K(X, Y)^{**}$.
Therefore, $(\phi_n)$ is weakly Cauchy in $K(X, Y)^*$. Since $K(X, Y)$ is an $M$-ideal in its bidual, by \cite{HWW}*{Chapter \Rmnum{3}, Corollary 3.7}, $K(X, Y)^*$ is weakly sequentially complete. Therefore, $(\phi_n)$ converges weakly  to some $\eta \in K(X, Y)^*$. Under the canonical identification of $K(X, Y)^*$ as a subspace of $L(X, Y)^*$ and under the canonical identification of $K(X, Y)^{**}$ with $L(X, Y)$, we get $ \lim_{n \to \infty} \phi_n(T)=\eta(T)=1$. Since $T$ is a smooth point, $\psi= \eta \in \text{ext}(B_{K(X, Y)^*})$. Then, by \cite{RS}*{Theorem 1.3}, we have $\psi = \phi_{x, y^*}$ for some $x \in S_X$ and $y^* \in S_{Y^*}$. Therefore $y^*(Tx)=\phi_{x, y^*}(T)=\psi(T)=1$ and hence $\|Tx\|=1$.  
\end{proof}

We now prove a result similar to \cite{GY}*{Theorem 1} and \cite{WW}*{Theorem 1} for a large class of Banach spaces $X$ and $Y$. 

\begin{cor}\label{gd cha}
   Let $X$ and $Y$ be reflexive Banach spaces such that $K(X, Y)$ is an M-ideal in $L(X, Y)$. Then $T$ is a smooth point of the closed unit ball of $L(X, Y)$ if and only if the following conditions hold:
   \begin{enumerate}
       \item There exists $x \in S_X$ such that $M_T=\{\pm x \}$.
       \item $Tx$ is a smooth point of $B_Y$.
       \item $\|T\|_e<1$.
   \end{enumerate}
\end{cor}
\begin{proof}
 Suppose $T$ is a smooth point. Then, by Theorem \ref{gdna},  let $x \in S_X$ be such that $\|Tx\|=1$. Choose $y^* \in S_{Y^*}$ such that $y^*(Tx)=1$. Then $J(T)=\{\phi_{x,y^*}\}$. Suppose $\|T\|_e=1$. Then, by the Hahn-Banach theorem, there exists $\phi \in S_{L(X, Y)^*}$ such that $\phi(T)=d(T, K(X, Y))=1$ and $\phi|_{K(X, Y)}=0$, that is, $\phi \in K(X, Y)^{\perp}$. Since $T$ is a smooth point, $\phi=\phi_{x, y^*}$ and hence $ \phi \in  K(X, Y)^* \cap K(X, Y)^{\perp}$. Since $K(X, Y)$ is an $M$-ideal in $L(X, Y)$, we have $K(X, Y)^* \cap K(X, Y)^{\perp} = \{0\}$. Hence $\phi=\phi_{x, y^*}=0$, which is a contradiction. Now, the conditions $(1)$ and $(2)$  follow from the smoothness of $T$ and Theorem \ref{gdna}.
 
 The converse follows from \cite{GY}*{Lemma 1}.
\end{proof}

As an application of Proposition \ref{ssdess} and Theorem \ref{gdna}, we obtain the following result.

\begin{prop}\label{GDFD}
  Let $X$ and $Y$ be reflexive Banach spaces such that $X$ and $Y^*$ have the Kadec-Klee property. Suppose that $K(X, Y)$ is an $M$-ideal in $L(X, Y)$. Then the norm of $L(X, Y)$ is G\^ateaux differentiable at $T \in S_{L(X, Y)}$  if and only if  the norm of $L(X, Y)$ is Fr\'echet differentiable at $T$.  
\end{prop}

\begin{proof}
    Suppose the norm of $L(X, Y)$ is G\^ateaux differentiable at $T \in S_{L(X, Y)}$. Then, by Corollary \ref{gd cha}, we have $\|T\|_e<1$. Hence, by Proposition \ref{ssdess}, the norm of $L(X, Y)$ is strongly subdifferentiable at $T$. Therefore, the norm of $L(X, Y)$ is Fr\'echet differentiable at $T$.
\end{proof}

 We now replace the $M$-ideal assumption with the approximation property to obtain the norm attainment of smooth points in $L(X, Y)$. Recall from \cite{R} that a Banach space $X$ is said to have the approximation property (AP) if, for every $\varepsilon>0$ and every compact subset $C$ of $X$, there exists a finite rank operator $A \in K(X)$ such that $\|x-Ax\|< \varepsilon$ for every $x \in C$. We denote the projective tensor product of Banach spaces $X$ and $Y$ by $X  \hat{\otimes}_{\pi} Y$. It is well known that the map $F : L(X, Y^*) \to (X\hat{\otimes}_{\pi}Y)^*$, given by $F(A)(u)=\sum_{n=1}^{m}(Ax_n)(y_n)$, is an onto linear isometry, where $u=\sum_{n=1}^{m}x_n\otimes y_n \in X  \hat{\otimes}_{\pi} Y$ (see \cite{R}).

\begin{thm}\label{gdnaa}
  Let $X$ and $Y$ be reflexive Banach spaces such that $X$ or $Y$ has the approximation property. If $T$ is a smooth point of the closed unit ball of $L(X, Y)$, then $T$ attains its norm.
\end{thm}
\begin{proof}
Let $T$ be a smooth point of the closed unit ball of $L(X, Y)$. Then $J(T)=\{\psi\}$, where $\psi \in \text{ext}\left(B_{L(X, Y)^*}\right)$.
    Let $(x_n)$ be a sequence in $S_X$ such that $\|Tx_n\| \to 1$. Choose $y^*_n \in S_{Y^*}$ such that $y^*_n(Tx_n)=\|Tx_n\|$. Let $\phi_n = \phi_{x_n, y^*_n}$. Then $\phi_n \in S_{L(X, Y)^*}$ and $\phi_n(T) \to 1$. Since $T$ is a smooth point, by \cite{M}*{Chapter 5, Theorem 5.4.19}, we have $\phi_n \xrightarrow{w^*} \psi$ in $L(X, Y)^*$. Since $X$ and $Y$ are reflexive, there exists a subsequence $(x_{n_k})$  of $(x_n)$ and $(y^*_{n_k})$ of $(y^*_n)$ such that $x_{n_k} \xrightarrow{w} x$ and $y^*_{n_k} \xrightarrow{w}y^*$ for some $x \in B_X$ and $y^* \in B_{Y^*}$. Then $\phi_{n_k} \xrightarrow{w^*}\psi$. Since $Y$ is reflexive, the map $F : L(X, Y) \to (X\hat{\otimes}_{\pi}Y^*)^*$,  given by $F(A)(u)=\sum_{n=1}^{m}z^*_n(Aw_n)$, is an onto linear isometry, where $u=\sum_{n=1}^{m}w_n\otimes z^*_n$. Hence $F^* : (X\hat{\otimes}_{\pi}Y^*)^{**} \to L(X, Y)^* $ is an onto linear isometry. Then, for $w \in X$ and $z^* \in Y^*$, it follows that $F^*(w\otimes z^*)=\phi_{w, z^*}$.  Since $(F^*)^{-1}=(F^{-1})^*$ is weak$^*$ continuous, we have $x_{n_k}\otimes y^*_{n_k} \xrightarrow{w^*}(F^*)^{-1}(\psi)$ in $(X\hat{\otimes}_{\pi}Y^*)^{**}$. Now, by \cite{CP}*{Lemma 1.5}, it follows that $x_{n_k} \otimes y^*_{n_k} \xrightarrow{w^*}x \otimes y^*$. Thus $F^*(x\otimes y^*)= \psi$. Since $F^*(x \otimes y^*)= \phi_{x, y^*}$, we have $\psi=\phi_{x,y^*}$. Thus $y^*(Tx)=\phi_{x,y^*}(T)=\psi(T)=1$ and hence $\|Tx\|=1$.
\end{proof}

We now replace the $M$-ideal assumption with the approximation property to prove a result similar to Proposition \ref{GDFD}.

\begin{prop}
    Let $X$ and $Y$ be reflexive Banach spaces such that $X$ and $Y^*$ have the Kadec-Klee property. Suppose that $X$ or $Y$ has the approximation property. Then the norm of $L(X, Y)$ is G\^ateaux differentiable at $T \in S_{L(X, Y)}$  if and only if  the norm of $L(X, Y)$ is Fr\'echet differentiable at $T$.   
\end{prop}
\begin{proof}
    Suppose the norm of $L(X, Y)$ is G\^ateaux differentiable at $T \in S_{L(X, Y)}$. Then, by Theorem \ref{gdnaa}, there $x \in S_X$ such that $\|Tx\|$. Since $T$ is a smooth point, it follows that $M_T= \{ \pm x\}$ and $Tx$ is a smooth point of $B_Y$. Let $J(Tx)=\{y^*\}$, where $y^* \in S_{Y^*}$. Since the norm of $L(X, Y)$ is G\^ateaux differentiable at $T$, we have $J(T)=\{\phi_{x,y^*}\}$. Recall that, since $Y$ is reflexive, the map $G : B(X\times Y^*) \to L(X, Y)$, given by $G(B)=L_B$ for $B \in B(X \times Y) $, is an onto linear isometry, where $L_B : X \to Y$ is defined as $L_B(x)(y^*)=B(x, y^*)$. Let $B \in B(X \times Y^*)$ be such that $L_B=T$. We now prove that $B$ has the weak$^*$-sequential-maximizing property. Let $((x_n, y_n^*))$  be a sequence in $ S_X \times S_{Y^*}$ such that $B(x_n, y_n^*) \to 1$. Let $\phi_n=\phi_{x_n, y^*_n}$. Then $\phi_n \in S_{L(X, Y)^*}$ and $\phi_n(T)=y^*_n(Tx_n)=T(x_n)(y^*_n)=B(x_n, y^*_n) \to 1$. Hence, by \cite{M}*{Chapter 5, Theorem 5.4.19}, we get $\phi_n \xrightarrow{w^*} \phi_{x, y^*}$ in $L(X, Y)^*$. Now let $((x_{n_k}, y^*_{n_k}))$ be a subsequence of $((x_n, y^*_n))$ such that $x_{n_k} \xrightarrow{w}w$ and $y^*_{n_k} \xrightarrow{w} z^*$ for some $w \in B_X$ and $z^* \in B_{Y^*}$. Since $(\phi_{n_k})$ is weak$^*$ convergent in $L(X, Y)^*$, it follows from the proof of Theorem \ref{gdnaa} that $(x_{n_k} \otimes y^*_{n_k})$ is weak$^*$ convergent in $(X\hat{\otimes}_{\pi}Y^*)^{**}$. Therefore, by \cite{CP}*{Lemma 1.5}, we get that $x_{n_k} \otimes y^*_{n_k}\xrightarrow{w^*} w\otimes z^*$ in $(X\hat{\otimes}_{\pi}Y^*)^{**}$. Now by applying $F^*$ as given in the proof of Theorem \ref{gdnaa}, we conclude that $\phi_{n_k} \xrightarrow{w^*} \phi_{w, z^*}$ in $L(X, Y)^*$. Thus $\phi_{w , z^*}= \phi_{x, y^*}$ and hence $\|Tw\|=1$. Therefore $w= \alpha x$, for some $|\alpha|=1$. Since $X$ has the Kadec-Klee property, we have $x_{n_k} \to w$ and hence $Tx_{n_k} \to Tw$. Therefore, $B(x_{n_k}, y^*_{n_k})=T(x_{n_k})(y^*_{n_k}) \to T(w)(z^*)=B(w, z^*)$. Hence $B$ has the weak$^*$-sequential-maximizing property. Thus, by Note \ref{note}, the norm of 
    $B(X\times Y^*)$ is strongly subdifferentiable at $B$.  Hence the norm of $L(X, Y)$ is strongly subdifferentiable at $T$, which completes the proof.
\end{proof}

In \cite{GI}*{Lemma 1.1}, it is proved that if the norm of $X^*$ is strongly subdifferentiable at $x^* \in X^*$, then $x^*$ attains its norm. We now investigate whether the analogous statement holds for operators between Banach spaces. That is, we investigate whether every operator at which the operator norm is strongly subdifferentiable must attain its norm.
Since $X^*$ is isometric to a closed subspace of $K(X, Y)$, one can easily see that if the norm of $L(X, Y)$ is strongly subdifferentiable at a rank one operator $T$, then $T$ attains its norm. However, such a result is not true even for rank two operators, as shown by the following example.
\begin{eg}\label{ssdnaeg}
Let $\ell^2_2$ denote the real Euclidean plane $\mathbb{R}^2$ with the $2$-norm and let $g : [0, 1] \to \ell^2_2$ be the function given by $g(t)= (\cos{t}, \sin{t})$. Consider the norm one operator $T \in L(L_1[0, 1], \ell_2^2)$, from \cite{KMMQ}*{Example 3}, given by $T(x)=\int_{0}^{1}x(t)g(t) dt$ for $x \in L_1[0, 1]$. We first show that the norm of $L(L_1[0, 1], \ell^2_2)$ is strongly subdifferentiable at $T$. By \cite{DU}*{Chapter \Rmnum{3}, Section 1, Lemma 4 and Theorem 5}, we have $L(L_1[0, 1], \ell^2_2)$ is linearly isometric to $L_{\infty}([0, 1], \ell^2_2)$. But it is easily seen that $L_{\infty}([0, 1], \ell^2_2)$ is linearly isometric to the real Banach space $L_{\infty}([0, 1], \mathbb{C})$. Since the complex Banach space $L_{\infty}([0, 1], \mathbb{C})$ is a $C^*$-algebra, by \cite{CPW}*{Theorem 1}, we have that the norm of $L_{\infty}([0, 1], \mathbb{C})$ is strongly subdifferentiable at $\tilde{g} \in L_{\infty}([0, 1], \mathbb{C}) $ given by $\tilde{g}(t)= e^{it}$. Hence the norm of $L_{\infty}([0, 1], \ell^2_2)$ is strongly subdifferentiable at $g$. Therefore the norm of $L(L_1([0, 1], \ell^2_2)$ is strongly subdifferentiable at $T$. However, it follows from \cite{KMMQ}*{Example 3} that $T$ does not attain its norm.
\end{eg}

We now give a sufficient condition under which strong subdifferentiability of the operator norm at $T$ implies that $T$ attains its norm.

\begin{thm}\label{ssdmna}
    Let $X$ and $Y$ be Banach spaces such that $K(X, Y)$ is an $M$-ideal in $L(X, Y)$. Suppose the norm of $L(X, Y)$ is strongly subdifferentiable at $T \in S_{L(X, Y)}$. Then $T^*$ attains its norm.
\end{thm}
\begin{proof}
 Since the adjoint of every compact operator attains its norm, we assume that $K(X, Y) \neq L(X, Y)$. Since $K(X, Y)$ is an $M$-ideal in $L(X, Y)$, by \cite{HWW}*{Chapter \Rmnum{1}, Proposition 1.12 and Remark 1.13}, we have $L(X, Y)^*=K(X, Y)^*\oplus_1 K(X, Y)^{\perp}$, that is, for any $f \in L(X, Y)^*$, there exists a unique $g \in K(X, Y)^*$ and $h \in K(X, Y)^{\perp}$ such that $\|f\|=\|g\|+\|h\|$. We now prove that $\text{ext}(J(T)) \cap K(X, Y)^* \neq \emptyset$.  Suppose, on the contrary, that $\text{ext}(J(T)) \cap K(X, Y)^*= \emptyset$. Since $J(T)$ is an extremal subset of $B_{L(X, Y)^*}$, by \cite{HWW}*{Chapter \Rmnum{1}, Lemma 1.5}, we conclude that $\text{ext}(J(T)) \subseteq \text{ext}(B_{K(X, Y)^{\perp}})$. Since $K(X, Y)^{\perp}$ is weak$^*$ closed, by the Krein-Milman theorem, we get $J(T) \subseteq K(X, Y)^{\perp}$. Now let $(x_n)$ be a sequence in $S_X$ such that $\|Tx_n\| \to 1$. Choose $y^*_n \in S_{Y^*}$ such that $y^*_n(Tx_n)=\|Tx_n\|$. Then $\phi_n = \phi_{x_n , y^*_n} \in S_{L(X, Y)^{*}}$ and $\phi_n(T) \to 1$. Since the norm of $L(X, Y)$ is strongly subdifferentiable at $T$, by \cite{FP}*{Theorem 1.2}, we get $d(\phi_n, J(T)) \to 0$. Observe that $\|\phi_n\|=\|\phi_n |_{K(X, Y)}\|=1$. Hence, by \cite{HWW}*{Chapter \Rmnum{1}, Proposition  1.12 and Remark 1.13}, each $\phi_n \in K(X, Y)^*$. Therefore, 
     $$d(\phi_n, J(T)) = \inf \{\|\phi_n- \psi\| : \psi \in J(T) \} 
     =\inf \{\|\phi_n\|+\|\psi\| : \psi \in J(T)\} 
      = 2,$$
 which is a contradiction. Thus, there exists $ \psi \in \text{ext}(J(T)) \cap K(X, Y)^*$. Now, by \cite{RS}*{Theorem 1.3}, we have $\psi= \phi_{x^{**}, y^*}$ for some $x^{**} \in S_{X^{**}}$ and $y^* \in S_{Y^*}$. Thus $x^{**}(T^*y^*)=\psi(T)=1$ and hence $\|T^*y^*\|=1$.
\end{proof}

As a consequence of Theorem \ref{ssdmna}, we have the following corollary.
\begin{cor}
    Let $X$ be a reflexive Banach space and $Y$ be Banach spaces such that $K(X, Y)$ is an $M$-ideal in $L(X, Y)$. Suppose the norm of $L(X, Y)$ is strongly subdifferentiable at $T \in S_{L(X, Y)}$. Then $T$ attains its norm.
\end{cor}

We now replace the $M$-ideal assumption with the approximation property to obtain another sufficient condition for norm attainment. We refer the reader to \cites{R,DU} for details on the Radon-Nikod\'{y}m property.
\begin{thm}\label{ssdana}
   Let $X$ and $Y$ be reflexive Banach spaces such that either $X$ or $Y$ has the approximation property. Suppose that the norm of $L(X, Y)$ is strongly subdifferentiable at $T \in S_{L(X, Y)}$. Then $T$
    attains its norm. 
\end{thm}
\begin{proof}
 Since $X$ and $Y$ are reflexive Banach spaces, by \cite{DU}*{Chapter \Rmnum{3}, Section 2, Corollary 13}, both $X$ and $Y$ have the Radon-Nikod\'{y}m property.  From \cite{R}*{Chapter 4, Corollary 4.7 and Corollary 4.13} and \cite{R}*{Chapter 5, Theorem 5.33}, we have
 $K(X, Y)= X^* \hat{\otimes}_{\epsilon}Y$ and $K(X, Y)^*=(X^* \hat{\otimes}_{\epsilon}Y)^*=X^{**}\hat{\otimes}_{\pi}Y^*= X\hat{\otimes}_{\pi}Y^*$. Now, by \cite{DU}*{Chapter \Rmnum{8}, Section 4, Theorem 7}, we have that
 $X\hat{\otimes}_{\pi}Y^*$ has the  Radon-Nikod\'{y}m property. Recall that the map $F : L(X, Y) \to (X\hat{\otimes}_{\pi}Y^*)^*$, given by $F(A)(u)=\sum_{n=1}^{m}y^*_n(Ax_n)$ for $A\in L(X, Y)$, is an onto linear isometry. Let $\widetilde{T}=F(T) \in (X\hat{\otimes}_{\pi}Y^*)^* $.
 Then the norm of $(X\hat{\otimes}_{\pi}Y^*)^*$ is strongly subdifferentiable at $\widetilde{T}$. Hence, by \cite{GI}*{Lemma 1.1}, we have that $J_{\widetilde{T}}=\{v \in S_{X\hat{\otimes}_{\pi}Y^*} : \widetilde{T}(v)= 1 \} \neq \emptyset$.
 Note that $J_{\widetilde{T}}$ is a non-empty, closed, convex, and bounded subset of  $X\hat{\otimes}_{\pi}Y^*$. Therefore, by \cite{RB}*{Chapter 3, Corollary 3.7.6}, we have that $J_{\widetilde{T}}$ contains an extreme point of $\overline{J_{\widetilde{T}}}^{w^*}$ in $(X\hat{\otimes}_{\pi}Y^*)^{**}$ .
 But from \cite{GI}*{Remarks 1.2}, we get $\overline{J_{\widetilde{T}}}^{w^*}=J(\widetilde{T})$. Let $\phi \in \text{ext}(J(\widetilde{T}))$ be such that $\phi \in J_{\widetilde{T}}$. Since $J_{\widetilde{T}}$ is an extremal subset of $B_{X\hat{\otimes}_{\pi}Y^*}$, it follows that $\phi$ is an extreme point of the closed unit ball of $X\hat{\otimes}_{\pi}Y^*=K(X, Y)^*$. Then, by \cite{RS}*{Theorem 1.3}, we have
 $\phi=\phi_{x, y^*}$ for some $x \in S_X$ and $y^* \in S_{Y^*}$. Hence $\|Tx\|=1$.
\end{proof}

\begin{rmk}
 Let $\mu$ and $\nu$ be positive measures on the measurable space $\Omega_1$ and $\Omega_2$ respectively. For $1<p, q< \infty$, by Theorem \ref{ssdana}, we have that if the norm of $L(L_p(\mu), L_q(\nu))$ is strongly subdifferentiable at an operator $T$, then $T$ attains its norm.     
\end{rmk}
The next two results essentially follow from \cite{FP}*{Theorem 2.5}. We denote the standard Schauder basis of $\ell_1$ by $(e_n)$.

\begin{prop}\label{nal1}
    Let $X$ be a Banach space and let $T \in S_{L(\ell_1, X)}$. Let $\mathcal{N}=\{n \in \mathbb{N} : \|Te_n\|=1 \}$. Then the norm of $L(\ell_1, X)$ is strongly subdifferentiable at $T$ if and only if $\mathcal{N} \neq \emptyset$,
    $\sup\{ \|Te_k\| : k \notin \mathcal{N} \} < 1$ and for every $\varepsilon >0$, there exists a $\delta >0$ such that  whenever $n \in \mathcal{N}$ and $f \in B_{X^*}$ satisfy $Re(f(Te_n))>1-\delta$, we have $d(f, J(Te_n))< \varepsilon$. In particular, if the norm of $L(\ell_1, X)$ is strongly subdifferentiable at $T$, then $T$ attains its norm at $e_n$ for every $n \in \mathcal{N}$, and $Te_n$ is a point of strongly subdifferentiability of the norm of $X$ for every  $n \in \mathcal{N}$.
\end{prop}
\begin{proof}
   Let $(\oplus_{n=1}^{\infty}X)_{\ell_{\infty}}$ be the Banach space of all bounded sequences in $X$ endowed with the supremum norm. Then the map $\chi : L(\ell_1, X) \to (\oplus_{n=1}^{\infty}X)_{\ell_{\infty}}$, given by $\chi(T)=(Te_n)$, for $T \in L(\ell_1, X)$ is an onto linear isometry.  Thus, the result follows from \cite{FP}*{Theorem 2.5}.
\end{proof}

\begin{prop}
    Let $X$ be a Banach space. Suppose the norm of $L(X, \ell_{\infty})$ is strongly subdifferentiable at $T \in S_{L(X, \ell_{\infty})}$. Then $T$ attains its norm.
\end{prop}
\begin{proof}
  Let $(\oplus_{n=1}^{\infty}X^*)_{\ell_{\infty}}$ be the Banach space of all bounded sequences in $X^*$ endowed with the supremum norm. For each $A \in  L(X, \ell_{\infty})$ and each $n \in \mathbb{N}$, define $x^*_n : X \to \mathbb{R}$ as $x^*_n(x)=(Ax)(n)$ for $x \in X$. Since $|x^*_n(x)|=|A(x)(n)|\leq \|A(x)\|_{\infty}\leq \|A\| \|x\|$ for every $x \in X$, we have $x^*_n \in X^*$ for every $n$.
    Now define $\Psi : L(X, \ell_{\infty}) \to (\oplus_{n=1}^{\infty}X^*)_{\ell_{\infty}}$ by  $\Psi(A)=(x^*_n)$ for $A \in L(X, \ell_{\infty})$. Then $\Psi$ is an onto linear isometry. Suppose the norm of $L(X, \ell_{\infty})$ is 
    strongly subdifferentiable at $T \in S_{L(X, \ell_{\infty})}$. Let  $(y^*_n)=\Psi(T)$. Since $\Psi$ is an onto linear isometry, the norm of $(\oplus_{n=1}^{\infty}X^*)_{\ell_{\infty}}$
    is strongly subdifferentiable at $(y^*_n)$. Therefore, by \cite{FP}*{Theorem 2.5},  there exists $k \in \mathbb{N}$ such that $\|y^*_k\|=1$ and the norm of $X^*$ is strongly subdifferentiable at $y^*_k$. Now, by \cite{GI}*{Lemma 1.1}, there exists $y\in S_X$
    such that $y^*_k(y)=1$. Then $\|Ty\| = \text{sup}_{n \in \mathbb{N}} |T(y)(n)| =\text{sup}_{n \in \mathbb{N}}|y^*_n(y)|=1$.
\end{proof}

\section{Density of operators whose norm is strongly subdifferentiable}\label{ssdden}
In this section, we provide conditions on the Banach spaces $X$ and $Y$ under which the set of all operators whose norm is strongly subdifferentiable forms a dense subset of $L(X. Y)$. It was proved in \cite{GMZ}*{Theorem 1} that there exists a Banach space $X$ such that the norm of $X$ is not strongly subdifferentiable at any nonzero point. For such a Banach space $X$, it follows from Proposition \ref{nal1} that the norm of $L(\ell_1, X)$ is not strongly subdifferentiable at any nonzero linear operator. Thus, it is not true in general that the set of all points at which the norm of $L(X, Y)$ is strongly subdifferentiable is dense in $L(X, Y)$. We use the notion of absolutely strongly exposing operators to study the density of operators at which the operator norm is strongly subdifferentiable.
    \begin{defn}[\cite{JMR}]\label{ase}
    Let $X$ and $Y$ be Banach spaces. An operator $T\in L(X, Y)$ is said to be an  absolutely strongly exposing operator if there exists $x \in B_X$ such that whenever a sequence $(x_n)$  
    in $B_X$ satisfies $\|Tx_n\| \to \|T\|$, there exists a sequence $(\theta_n)$ in $\mathbb{T}$ such that $\theta_n x_n \to x$, where $\mathbb{T} = \{ \pm 1 \}$. 
\end{defn}

\begin{rmk}
    Let $X$ and $Y$ be Banach spaces and let $T \in L(X, Y)$ be an absolutely strongly exposing operator. Let $x \in B_X$ be as in the Definition \ref{ase}. Then it follows from the definition that $T$ attains its norm at $x$ and $M_T =\{\pm x\}$. Hence, the identity operator $I \in L(X)$ is not an absolutely strongly exposing operator as $M_I = S_X$. However, it follows from \cite{MJAP}*{Proposition 4.5} and \cite{FP}*{Theorem 1.2} that the norm of $L(X)$ is strongly subdifferentiable at the identity operator $I$. Furthermore, the norm of $L(X, Y)$ need not be strongly subdifferentiable at absolutely strongly exposing operators. Let $Y$ be a Banach space such that the norm of $Y$ is not strongly subdifferentiable at any nonzero vector.  Since $\ell_1$ has RNP, it follows from  \cite{JMR}*{Proposition 1.1 (a)} that the set of all  absolutely strongly exposing  operators are dense in $L(\ell_1, Y)$. However, by Proposition \ref{nal1}, we get that the norm of $L(\ell_1, Y)$ is not strongly subdifferentiable at any norm zero operator.
\end{rmk}
We now present a class of Banach spaces $X$ and $Y$ such that the norm of $L(X, Y)$ is strongly subdifferentiable at all absolutely strongly exposing operators.

\begin{prop}\label{asessd}
    Let $X$ and $Y$ be Banach spaces such that $B_{Y^*}$ is weak$^*$ sequentially compact and $Y$ has the $w^*$-Kadec-Klee property. If $T \in S_{L(X. Y)}$ is an absolutely strongly exposing operator, then the norm of L(X, Y) is strongly subdifferentiable at $T$.
\end{prop}
\begin{proof}
Observe that $L(X, Y)$ canonically embeds isometrically into $L(X, Y^{**})$. Recall that the map $G : B(X\times Y^*) \to L(X, Y^{**})$ defined by $G(B)=L_B$ is an onto linear isometry for $B \in B(X \times Y^*)$, where $L_B : X \to Y$ is defined as $L_B(x)(y^*)=B(x, y^*)$. Let $B \in B(X \times Y^*)$ be such that $L_B=T$. We first show that $B$ attains its norm. Since $T$ is an absolutely strongly exposing operator, there exists $x \in S_X$ such that $\|Tx\|=1$. Let $y^* \in S_{Y^*}$ be such that $y^*(Tx)=1$.
      Then $B(x, y^*)=(Tx)(y^*)=y^*(Tx)=1$. Assume $B$ does not satisfy the sufficient condition in \cite{SS}*{Lemma 2.5}. Then there exists $\varepsilon >0$ such that 
      for every $n \in \mathbb{N}$, there exists $(x_n, y^*_n) \in S_X \times S_{Y^*}$ such that $B(x_n, y^*_n)>1-\frac{1}{n}$ and $\max \{ \|u-x_n\|, \|z^*-y^*_n\|\} \geq \varepsilon$ for every $(u, z^*) \in S_X \times S_{Y^*}$ satisfying $B(u, z^*)=1$. Observe that $1-\frac{1}{n} < B(x_n, y^*_n)=(Tx_n)(y^*_n) \leq \|Tx_n\| \|y^*_n\|\leq \|Tx_n\| \leq 1$. Hence $\|Tx_n\| \to 1$. Thus, there exists a 
      sequence $(\theta_n)$ in $\mathbb{T}$ such that $\theta_n x_n \to x$. Now, by compactness of $\mathbb{T}$, we can find a $\theta \in \mathbb{T}$ and a subsequence $(x_{n_k})$ of $(x_n)$
      such that $x_{n_{k}} \to \theta x$. Therefore, $Tx_{n_{k}} \to T(\theta x)$. Since $B_{Y^*}$ is $w^*$-sequentially compact, $(y^*_{n_{k}})$ has a weak$^*$ convergent subsequence, which we again denote by $(y^*_{n_k})$, that converges to $y^* \in B_{Y^*}$ in the weak$^*$ topology. Since $Tx_{n_k} \to T(\theta x)$, we have $B(x_{n_k}, y^*_{n_k})=(Tx_{n_k})(y^*_{n_k}) \to T(\theta x)(y^*)=B(\theta x, y^*)$. Hence $B(\theta x, y^*)=1$ and $\|x\|=\|y^*\|=1$. Thus
      $x_{n_k} \to\theta x$  and $y^*_{n_k} \to y^*$, which is a contradiction. Hence the norm of $B(X \times Y^*)$ is strongly subdifferentiable at $B$. Therefore, the norm of $L(X, Y)$ is strongly subdifferentiable at $T$.
\end{proof} 

The next result follows immediately from \cite{JMR}*{Proposition 1.1 (a)} and Proposition \ref{asessd}.
\begin{cor}\label{ssdd}
    Let $X$ be a Banach space with RNP, $Y$ be a Banach space such that $B_{Y^*}$ is weak$^*$ sequentially compact, and $Y$ has the $w^*$-Kadec-Klee property.
    Then the set of all operators at which the norm of $L(X, Y)$ is strongly subdifferentiable is dense in $L(X, Y)$. In particular, if $X$ is a Banach space with RNP, then the set of all functionals at which the norm of $X^*$ is strongly subdifferentiable is dense in $X^*$.
\end{cor}

\begin{rmk}
 Let $\mu$ and $\nu$ be positive measures on the measurable space $\Omega_1$ and $\Omega_2$ respectively. Let $(X, Y)$ be one of the following pairs of classical Banach spaces: $(L_p(\mu), L_q(\nu))$, $(L_p(\mu), c_0)$, $(\ell_1, L_p(\mu))$  and $(\ell_1, c_0)$, where $1<p, q<\infty$.  Then, by Corollary \ref{ssdd}, we have that the set of all operators at which the norm of $L(X, Y)$ is strongly subdifferentiable is dense in $L(X, Y)$. Moreover, if $X$ is a reflexive Banach space such that $K(X)$ is an $M$-ideal in $L(X)$, then it follows from \cite{HWW}*{Chapter \Rmnum{6}, Proposition 4.15 and Theorem 4.17} and Corollary \ref{ssdd} that the set of all operators at which the norm of $L(X)$ is strongly subdifferentiable is dense in $L(X)$.
\end{rmk}

\section*{Funding}
The research of the second named author is supported by the Prime Minister's Research Fellowship (PMRF ID - 3103662).

\section*{Disclosure statement}
No potential conflict of interest was reported by the authors.

\bibliography{ssdbibliography.bib}
\bibliographystyle{amsplain}
\end{document}